\documentclass{article}

\usepackage[utf8]{inputenc}
\usepackage{lmodern}
\usepackage{microtype}
\usepackage{geometry}
\usepackage{mathtools}
\usepackage{amsthm}
\usepackage{thmtools, thm-restate}
\usepackage{amsfonts}
\usepackage{amssymb}
\usepackage{tikz-cd}
\usepackage{todonotes}

\usepackage{hyperref}
\usepackage{enumitem}
\usepackage[capitalise]{cleveref}

\definecolor{Redder Purple}{RGB}{210,0,100}

\renewcommand{\epsilon}{\varepsilon}
\renewcommand{\phi}{\varphi}

\newcommand{\cF}{\mathcal{F}}

\newcommand{\cN}{\mathcal{N}}

\newcommand{\cX}{\mathcal{X}}

\newcommand{\bQ}{\mathbb{Q}}

\newcommand{\bZ}{\mathbb{Z}}

\newcommand{\fM}{\mathfrak{M}}
\newcommand{\fN}{\mathfrak{N}}

\DeclareMathOperator{\ran}{ran}
\DeclareMathOperator{\dom}{dom}
\DeclareMathOperator{\im}{im}

\DeclareMathOperator{\Sym}{Sym}
\DeclareMathOperator{\Stab}{Stab}
\DeclareMathOperator{\Fix}{Fix}

\newcommand{\NS}{\mathsf{NS}}
\newcommand{\NSab}{\NS_{\mathrm{ab}}}

\newcommand{\BPIT}{\mathsf{BPI}}

\newcommand{\LOP}{\mathsf{LOP}}

\newcommand{\TC}{\mathsf{TC}}

\newcommand{\ZF}{\mathsf{ZF}}
\newcommand{\ZFC}{\mathsf{ZFC}}
\newcommand{\ZFA}{\mathsf{ZFA}}

\newcommand{\AC}{\mathsf{AC}}
\newcommand{\ACfin}{\AC_{\mathrm{fin}}}
\newcommand{\DC}{\mathsf{DC}}
\newcommand{\MC}{\mathsf{MC}}

\newcommand{\isom}{\cong}
\newcommand{\abs}[1]{\lvert#1\rvert}

\usepackage{centernot}

\theoremstyle{definition}
\newtheorem{definition}{Definition}[section]
\newtheorem{notation}[definition]{Notation}

\theoremstyle{plain}
\newtheorem{theorem}[definition]{Theorem}
\newtheorem{cor}[definition]{Corollary}
\newtheorem{proposition}[definition]{Proposition}
\newtheorem{lemma}[definition]{Lemma}

\newtheorem*{induction hypotheses}{Induction Hypotheses}

\theoremstyle{remark}
\newtheorem{claim}{Claim}[theorem]

\newtheorem{example}[definition]{Example}

\newenvironment{claimproof}{\begin{proof}}{\end{proof}}

\newlist{sublemma}{enumerate}{1}
\setlist[sublemma,1]{label=\textup{(\alph*)}}

\newcommand{\FA}[1]{\mathbf{FA}(#1)}
\newcommand{\F}[1]{\mathbf{F}(#1)}

\title{Free abelian groups and the Axiom of Choice}
\author{Dhruv Kulshreshtha and I.\ Scott}

\begin{document}

\maketitle

\begin{abstract}
    The Nielsen--Schreier theorem, that every subgroup of a free group is free, was a key early result in combinatorial group theory.  We study the abelian analogue -- that every subgroup of a free abelian group is free abelian -- in the context of the Axiom of Choice.  Improving on earlier work of Philipp Kleppmann, we show that, for every infinite cardinal $\kappa$, this principle is not provable from Dependent Choice for sequences of length $\kappa$, and that it implies the Axiom of Choice for families of nonempty finite sets.  We further show that a generalization of the abelian Nielsen--Schreier theorem, namely the theorem that submodules of free modules over PIDs are free, is equivalent to the Axiom of Choice.
\end{abstract}

%%%%%%%%%%
%%%%%%%%%%
\section{Introduction}
%%%%%%%%%%
%%%%%%%%%%

The Nielsen--Schreier theorem ($\NS$) states that every subgroup of a free group is free. Nielsen proved the theorem for finitely generated subgroups \cite{Nielsen-1921}, and Schreier subsequently proved it in full generality \cite{Schreier-1927}. As early as 1930, Levi observed that Schreier's proof uses some form of the Axiom of Choice ($\AC$) \cite{Levi-1930}. Since every known proof of $\NS$ uses some form of choice, it is natural to ask whether $\NS$ implies $\AC$ over $\ZF$.

In 1962, L\"auchli showed that $\NS$ cannot be proven in $\ZFA$, i.e., that $\neg\NS$ is consistent with $\ZFA$ \cite{Lauchli1962}. ($\ZFA$ is Zermelo--Fraenkel set theory with atoms and without $\AC$. Independence from $\ZFA$ is now a standard stepping stone to independence from $\ZF$. See \cref{sec: independence from DCkappa} and \cite{Jech-1973} for further discussion.) In particular, he showed that $\NS$ fails in the Basic Fraenkel Model ($\mathcal{N}_1$ in \cite{HowardRubin}). Using the Jech--Sochor embedding theorem \cite{Jech-Sochor-1966-1}, it can be shown that $\neg\NS$ is consistent with $\ZF$ \cite{Jech-Sochor-1966-2}. See also Chapters 6 and 10 of \cite{Jech-1973}.

In 1985, Howard showed that $\NS$ implies $\ACfin$, the Axiom of Choice for families of nonempty finite sets \cite{Howard-FreeGps-1985}. Kleppmann provided a shorter proof in \cite{Kleppmann-arxiv-2015}. In his thesis, Kleppmann showed that a version of the same argument proves $\ACfin$ from the weaker assumption that every normal subgroup of a free group is free \cite{Kleppmann-thesis}. 

Howard and Kleppmann also showed that several natural strengthenings of $\NS$ are equivalent to $\AC$. Howard first required each subgroup of a free group to admit a basis with the \textit{Nielsen property} \cite{Howard-FreeGps-1985}. He later proved that the weaker requirement of a \textit{level} basis suffices \cite{Howard-LevelSets-1987}. Kleppmann obtained another such equivalence by requiring a \textit{reduced} basis \cite{Kleppmann-thesis,Kleppmann-NS-and-LOP}.

In trying to understand the strength of $\NS$ as a choice principle, Kleppmann showed that the Linear Ordering Principle ($\LOP$) does not imply $\NS$ over $\ZF$ \cite{Kleppmann-NS-and-LOP}. He constructed a variation of Mostowski's linearly ordered model in which $\LOP$ holds and $\NS$ fails, and transferred the result to $\ZF$ using the Jech--Sochor embedding theorem. Since $\LOP$ easily implies $\ACfin$ (for example, by taking the least element of each finite set in a linear ordering of the union), it follows that $\NS$ is strictly stronger than $\ACfin$.

In his thesis, Kleppmann obtained the stronger result that the Boolean Prime Ideal theorem ($\BPIT$) does not imply $\NS$ \cite{Kleppmann-thesis}, by showing that $\NS$ fails in the Dawson--Howard model ($\mathcal{N}_{29}$ in \cite{HowardRubin}), which is known to satisfy $\BPIT$ \cite[Note~136]{HowardRubin}. Tachtsis subsequently showed that $\BPIT$ also holds in Kleppmann's model and that $\NS$ fails in Mostowski's original linearly ordered model ($\mathcal{N}_3$ in \cite{HowardRubin}) \cite{Tachtsis-NS-BPIT-2018}.

In a recent preprint, Niemiro builds upon work of Blass \cite{Blass-cohomology-1983} and presents an argument that $\NS$ itself implies $\AC$ over $\ZF$ \cite{Niemiro-2026}.

%%%%%%%
%%%%%%%
%%%%%%%

In this paper, we study the abelian analogue of the Nielsen--Schreier theorem as a choice principle. Following Kleppmann, we denote by $\NSab$ the assertion that every subgroup of a free abelian group is free abelian. The finite-rank case of $\NSab$ goes back to Dedekind in 1877 \cite{Dedekind-1877-finite-rank-free-ab} and does not require $\AC$. For arbitrary rank, every known proof uses some form of $\AC$. For instance, the usual proof begins by well-ordering a basis of the ambient group.\footnote{The earliest account of the well-ordering proof we have found appears in \cite[Ch.II \S 2]{Lefschetz-1942}. Lefschetz describes his proof as ``shorter and more intuitive than alternates resting upon Zorn's theorem.''}

In 1979, Blass constructed a permutation model containing a projective abelian group $P$ that is not free \cite[Example 7.1]{Blass-1979-inj-proj}. Let $\FA{P}$ denote the free abelian group on the underlying set of $P$. By projectivity, the canonical surjection $\FA{P} \to P$ splits, so $P$ is isomorphic to a subgroup of $\FA{P}$. Consequently, $\NSab$ cannot be proven in $\ZFA$. Using the Jech--Sochor embedding theorem, it can be shown that $\neg\NSab$ is consistent with $\ZF$.

Kleppmann showed that $\NSab$ implies the Axiom of Choice for families of pairs ($\AC_2$) \cite{Kleppmann-thesis}. He also proved that $\BPIT$ does not imply $\NSab$, by showing that $\NSab$ fails in the Dawson--Howard model. Since $\BPIT$ easily implies $\AC_2$, it follows that $\NSab$ is strictly stronger than $\AC_2$.

%%%%%%%
%%%%%%%
%%%%%%%

This paper is organized as follows. In Section~\ref{sec: Preliminaries}, we recall relevant definitions and fix our notation for free groups, free abelian groups, and choice principles.

In Section~\ref{sec: submod of free mod over PID implies AC}, we show that a natural algebraic generalization of $\NSab$ is equivalent to $\AC$ over $\ZF$. Namely, we consider the following assertion: For every principal ideal domain $R$, every submodule of a free $R$-module is free. ($\NSab$ is the case $R=\bZ$ of this statement.) In Theorem~\ref{thm: submod of free mod implies AC}, we use this assertion to prove that, for every field $k$, every $k$-vector space has a basis. Blass proved that the latter statement is equivalent to $\AC$ over $\ZF$ \cite{Blass1984}.

It is worth noting that determining the strength of $\NSab$ as a choice principle presents a difficulty similar to that of determining the strength of the statement that every vector space over a specific field, say $k=\bQ$, has a basis. Blass asked whether this statement already implies $\AC$ \cite{Blass1984}. Howard and Tachtsis studied this question in \cite{Howard-Tachtsis-2013}. 

In a recent preprint, Guo argues that, for a fixed field $k$, the existence of a basis for every $k$-vector space implies $\AC$ over $\ZF$ \cite{Guo-2026-vector-space}. Combining this implication with the proof of Theorem~\ref{thm: submod of free mod implies AC} gives the following strengthening: The assertion that, for a fixed field $k$, every submodule of a free $k[x]$-module is free implies $\AC$ over $\ZF$ (Corollary~\ref{cor: strengthening submod of free mod implies AC}).

In Section~\ref{sec: NSab implies ACfin}, we strengthen Kleppmann's result \cite{Kleppmann-thesis} that $\NSab$ implies $\AC_2$ by showing that $\NSab$ implies $\ACfin$.  Our proof borrows his techniques and in particular his notion of \emph{representative functions}, which name representatives of some set $X$ we are choosing an element from inside a particular subgroup $G$ of a free abelian group.

In Section~\ref{sec: independence from DCkappa}, we show that for any fixed infinite cardinal $\kappa$, the principle of dependent choice for sequences of length $\kappa$ ($\DC_\kappa$) does not imply $\NSab$ over $\ZF$. It is known that the principle $(\forall\kappa)\DC_\kappa$ is equivalent to $\AC$ over $\ZF$ \cite[Theorem~8.1(c)]{Jech-1973}. Karagila has suggested that if a choice principle is not provable from any $\DC_\kappa$, then it may be equivalent to the Axiom of Choice or ``orthogonal'' to $\DC_\kappa$-like principles \cite{Karagila-2012}. For each $\kappa$, we define a permutation model $\fM_\kappa$ in which $\DC_\kappa$ holds. We then adapt Kleppmann's argument to show that $\NSab$ fails in $\fM_\kappa$ \cite{Kleppmann-thesis}. Pincus's transfer theorem gives a model of $\ZF$ in which $\DC_\kappa$ holds and $\NSab$ fails \cite{Pincus_AddingDC}. Based in part on this result, we conjecture that $\NSab$ is equivalent to $\AC$.

In Section~\ref{sec: existence of transversals}, we note two equivalents of $\AC$ that came up in our investigations. We were unable to find these exact statements in the literature. We expect that these results are folklore, but we record them as a reference for others.

This work is part of an ongoing project that we began in January, 2026. Recent interest in related questions prompted us to make this preprint available now.

\medskip
\noindent\textbf{Acknowledgements.} 
We thank Andreas Blass, Mitchell Fabri, Thomas Forster, Philipp Kleppmann, Joe Miller, and Isaac Viviano for helpful conversations.  The second author wishes to thank Governor Dodge State Park for providing a very pleasant environment in which to think about this project.

\medskip
\noindent\textbf{AI Statement.} We used ChatGPT-6.2 Astra to help find references and Claude Opus 5.5 to look over a final draft of the manuscript. The theorems and proofs are due to the authors.

%%%%%%%%%%
%%%%%%%%%%
\section{Preliminaries}\label{sec: Preliminaries}
%%%%%%%%%%
%%%%%%%%%%

\subsection{Group theory}\label{subsec: prelim Gp Theory}

\begin{definition}[Free groups]
We make the following definitions:
    \begin{itemize}
        \item Let $X$ be a set and $X^{-1}$ a disjoint set of formal inverses for $X$.  A word $w$ over $X \sqcup X^{-1}$ is \emph{reduced} if there are no subwords of the form $xx^{-1}$ or $x^{-1}x$.

        \item A \emph{basis} $B$ of a group $F$ is a subset of $F$ such that every element of $F$ is equivalent to a unique reduced word in $B \sqcup B^{-1}$.

        \item A group is \emph{free} if it has a basis. We write $\F B$ for the free group with basis $B$.
    \end{itemize}
\end{definition}

\begin{definition}[Free abelian group]
    A group is \emph{free abelian} if it is isomorphic to the abelianization $F/[F,F]$ of a free group $F$.  
    
    Equivalently, a group $G$ is free abelian if it admits an \emph{abelian basis} $B$, that is, a subset $B \subseteq G$ such that each element of $G$ is equivalent to a unique term of the form $\sum_{b \in B} n_b \cdot b$, where $n_b \in \bZ$ for all $b \in B$ and $n_b = 0$ for all but finitely many $b$.  We call such terms \emph{commuting words}.

    Write $\FA{B}$ for the free abelian group with basis $B$.
\end{definition}

If $K \leq F$, $K$ has a basis $A$, and $F$ has a basis $B$, then for every $x \in K$, we write $(x)_A$ (respectively $(x)_B$) for the reduced $A$-word (respectively $B$-word) representing $x$.  We use the same notation in the abelian context.

\smallskip

The key theorems are the following.

\begin{theorem}[Nielsen--Schreier Theorem]
    Let $F = \F B$ and let $K \leq F$.  Then $K$ is free (i.e., there is a set $A$ such that $K = \F A$).
\end{theorem}

\begin{theorem}[Abelian Nielsen--Schreier Theorem]
    Let $F = \FA B$ and let $K \leq F$.  Then $K$ is free abelian (i.e., there is an abelian basis $A$ such that $K = \FA A$).
\end{theorem}

%%%%%%%%%%
%%%%%%%%%%
\subsection{Standard Choice principles}\label{subsec: Choice principles}
%%%%%%%%%%
%%%%%%%%%%

\begin{definition} 
\label{def:choice-func}
Given a family $\mathcal{X}$ of nonempty sets, by a \textit{choice function} on $\mathcal{X}$, we mean a function $f: \mathcal{X} \to \bigcup \mathcal{X}$ such that, for every $X\in \mathcal{X}$, $f(X)\in X$.
\end{definition}

\begin{definition}[Abbreviations] 
\label{def:abbr}
Let $n$ be a positive integer and $\kappa$ be an infinite cardinal. We use the following abbreviations.
\begin{enumerate}
    \item[$\AC$] Axiom of Choice: Every family of nonempty sets admits a choice function \cite[Form 1]{HowardRubin}.
    
    \item[$\ACfin$] Choice for families of nonempty finite sets: Every family $\{X_i \mid i \in I\}$, where $X_i$ is nonempty and finite for every $i\in I$, admits a choice function \cite[Form 62]{HowardRubin}.
    
    \item[$\AC_n$] Choice for families of $n$-element sets: Every family $\{X_i \mid i \in I\}$, where $|X_i| = n$ for every $i\in I$, admits a choice function \cite[Form 45($n$)]{HowardRubin}.

    \item[$\BPIT$] Boolean Prime Ideal theorem: Every proper ideal in a Boolean algebra can be extended to a prime ideal \cite[Form 14]{HowardRubin}.

    \item[$\DC_\kappa$] Principle of Dependent Choice for $\kappa$: For every nonempty set $X$, if $R$ is a binary relation such that for every ordinal $\alpha < \kappa$ and every $f:\alpha \to X$ there is some $y \in X$ such that $f\ R\ y$, then there is $f : \kappa \to X$ such that for every $\alpha < \kappa$, $f\upharpoonright\alpha\ R\ f(\alpha)$.

    \item[$\LOP$] Linear Ordering Principle: Every set can be linearly ordered \cite[Form 30]{HowardRubin}.

    \item[$\MC$] Multiple Choice: For every family $\mathcal{X}$ of nonempty sets, there is a function $f$ such that for every $X\in \mathcal{X}$, $f(X)$ is a nonempty finite subset of $X$ \cite[Form 67]{HowardRubin}.

    \item[$\NS$] Nielsen--Schreier: For every set $X$ and every subgroup $K \leq \F{X}$, $K$ is free \cite[Form 68]{HowardRubin}.

    \item[$\NSab$] For every set $X$ and every subgroup $K \leq \FA{X}$, $K$ is free abelian.

    \item[$\TC_\kappa$] $\kappa$-Trichotomy: For every set $X$, $\abs{X} < \kappa$, $\abs{X} > \kappa$, or $\abs{X} = \kappa$.
\end{enumerate}
\end{definition}

We use the standard abbreviation $\ZF$ for Zermelo--Fraenkel set theory and $\ZFC$ for $\ZF+\AC$, and we assume throughout that $\ZF$ is consistent. We also use $\ZFA$ for Zermelo--Fraenkel set theory with atoms (see \cite[Ch.~4.1]{Jech-1973}). $\ZF$ is equivalent to $\ZFA$ plus the axiom that there are no atoms, so $\ZFA$ is consistent if $\ZF$ is. In fact, the consistency of $\ZF$ implies the consistency of $\ZFA$ plus the axiom that there are infinitely many atoms \cite[Problem 4.6.1]{Jech-1973}.

%%%%%%%%%%
%%%%%%%%%%
\section{Submodules of free modules over a PID}\label{sec: submod of free mod over PID implies AC}
%%%%%%%%%%
%%%%%%%%%%

As mentioned in the introduction, $\NSab$ is the case $R=\bZ$ of the following assertion: For every principal ideal domain $R$, every submodule of a free $R$-module is free. The usual proof of this general theorem begins by well-ordering a basis of the ambient module.\footnote{The earliest account of this proof we have found is in \cite[Ch.V \S6, Lemma 6.8]{Eilenberg-Steenrod-1952}: ``We assume the choice axiom, and may therefore suppose the elements of [the basis of the ambient module] are well ordered.'' $\NSab$ is stated as a corollary immediately after this result.} 

We show that, over $\ZF$, this assertion in turn implies $\AC$. In particular, we use this assertion to prove that every vector space has a basis, which is known to be equivalent to $\AC$ \cite{Blass1984}.

\begin{theorem}\label{thm: submod of free mod implies AC} Over $\ZF$, the assertion that, for every principal ideal domain $R$, every submodule of a free $R$-module is free implies that, for every field $k$, every $k$-vector space has a basis. Consequently, this assertion implies $\AC$.
\end{theorem}

\begin{proof} Assume that, for every PID, every submodule of a free module is free. 

Fix a field $k$ and a $k$-vector space $V$. Let $R=k[x]$, which is a PID. We may regard $V$ as an $R$-module on which $x$ acts as zero. Let $F$ be the free $R$-module indexed by $V$, i.e.,
\[ F = \bigoplus_{v\in V} R,\]
whose elements are formal sums of the form $\sum_{v\in V}p_v(x)\, e_v$, where all but finitely many $p_v(x)$'s are zero.

The $R$-module map $\pi : F \to V$ given by
\[
\sum_{v\in V}p_v(x)\, e_v \mapsto \sum_{v\in V} p_v(0)\, v
\]
is a surjection, since $\pi(e_v)=v$. Let $M = \ker(\pi)$. Then, by the first isomorphism theorem, $V \isom F/M$. Since $M$ is a submodule of $F$, and $R$ is a PID, $M$ has an $R$-basis $B$. In particular, 
\[
M \isom \bigoplus_{b\in B} R.
\]

Let $xM$ be the $R$-submodule $xM=\{xm \mid m\in M\}$ of $M$ and $(x)$ be the principal ideal generated by $x$ in $R$. Then taking quotients gives 
\[ M/xM \isom \bigoplus_{b\in B}\left(R/(x)\right) \isom \bigoplus_{b\in B}k. \]
So, $M/xM$ is a free $k$-module.

Now note that $xF\subseteq M$, since for every $a\in F$, $\pi(xa)=0$. We can then define a $k$-linear map $\phi: F \to M/xM$ by 
\[a \mapsto xa + xM\] 
such that $\ker(\phi) = M$. (To see this note that if $a\in M$, then $xa\in xM$, so $\phi(a)=0$. Conversely, if $\phi(a)=0$, then $xa=xm$ for some $m\in M$. Since multiplication by $x$ is injective on the free $k[x]$-module $F$, $a=m\in M$.)

Once again, by the first isomorphism theorem, $F/M\isom \im(\phi)$. It follows that $V\isom \im(\phi)$. Since $\im(\phi)$ is a $k$-submodule of the free $k$-module $M/xM$, and $k$ is a PID, $\im(\phi)$ is a free $k$-module. Since $V\isom \im(\phi)$, $V$ is a free $k$-module, as desired.
\end{proof}

For a fixed field $k$, our proof uses the hypothesis only for modules over $k$ and $k[x]$. In fact, the hypothesis for $k[x]$ suffices. If $M$ is a submodule of a free $k$-module $F$, then $M[x]$ is a submodule of the free $k[x]$-module $F[x]$. The hypothesis gives a $k[x]$-basis for $M[x]$, whose reduction modulo $x$ is a $k$-basis for $M[x]/xM[x] \isom M$. Thus, we obtain the following:

\begin{theorem}\label{thm: specific field submod of free mod implies vs} Over $\ZF$, for a fixed field $k$, if every submodule of a free $k[x]$-module is free then every $k$-vector space has a basis.
\end{theorem}

As mentioned earlier, Guo argues that, for a fixed field $k$, every $k$-vector space having a basis implies $\AC$ over $\ZF$ \cite{Guo-2026-vector-space}. From this implication, we get:

\begin{cor}\label{cor: strengthening submod of free mod implies AC} Over $\ZF$, for a fixed field $k$, the assertion that every submodule of a free $k[x]$-module is free implies $\AC$.
\end{cor}

%%%%%%%%%%
%%%%%%%%%%
\section{Abelian Nielsen--Schreier implies the Axiom of Choice for families of finite sets}\label{sec: NSab implies ACfin}
%%%%%%%%%%
%%%%%%%%%%

Kleppmann shows in \cite{Kleppmann-thesis} that $\NSab$ implies $\AC_{2}$.  We strengthen his result to show that $\NSab$ implies $\ACfin$, drawing on his techniques. This implication is strict as Kleppmann (\cite[Section 6.2]{Kleppmann-thesis}) has shown that $\NSab$ fails in the Dawson--Howard model ($\cN29$ in \cite{HowardRubin}), which satisfies $\BPIT$ \cite[Note~136]{HowardRubin}, hence also $\ACfin$.

\smallskip

The idea, following \cite{Kleppmann-arxiv-2015} and \cite{Kleppmann-thesis}, is that, given an appropriately chosen $G \leq \FA{\bigcup \cX}$ and a basis $B$ of $G$, one can define a \emph{representative function} $f_X: X \to G$ such that $f_X(x)$ ``represents $x$ in $G$''.  If the representative function is chosen carefully, the function $x \mapsto x - f_X(x)$ will be a constant function, say with image $\alpha_X$.  The spelling of $\alpha_X$ in terms of the original basis $\bigcup \cX$ can then be used to choose some element $c_\cX(X) \in X$.

It is notable that Kleppmann's argument is reminiscent of Blass' proof that the assertion that every vector space has a basis is equivalent to $\AC$ \cite{Blass1984}.  In Blass' argument, however, $\bigcup \cX$ is in fact a subset of the vector space in question, so there is no need for representative functions.  

\smallskip

We follow Kleppmann's strategy.  However, our representative functions are more complicated than those in \cite{Kleppmann-thesis} and thus our proof is more involved.  Nonetheless, his technique (and hence Blass') is at the heart of the argument.  We start by proving the $\AC_{\leq 3}$ case separately as a demonstration of the ideas in a simpler setting. 

The main obstruction to extending this to infinite sets is that we use an inductive argument to reduce to the case when the sets $X$ have a definable cyclic order, which is then used to define $f_X$.  This argument fails once $\cX$ contains infinite sets.

%%%%%%%%%%
%%%%%%%%%%
\subsection{Abelian Nielsen--Schreier implies Axiom of Choice for families of 3-element sets}
%%%%%%%%%%
%%%%%%%%%%

\begin{theorem}
\label{NSab implies AC_3}
    Over $\ZF$, $\NSab$ implies  $\AC_{\leq 3}$. 
\end{theorem}

\begin{proof}
    Assume $\NSab$.
    
    Let $\cX$ be a set such that $|X| \leq 3$ for all $X \in \cX$.  We assume that we have pre-processed $\cX$ by first closing under nonempty subsets and then replacing each $X \in \cX$ by $X \times \{X\}$.  Building a choice function for this set produces a choice function for the original set; we implicitly identify $(x, X)$ with $x \in X$.
     
    Write $\cX_{n}$ for the collection of $X \in \cX$ of cardinality $n$ and $\cX_{\leq n}$ for the collection of $X \in \cX$ of cardinality at most $n$.  By \cite[Prop 6.5]{Kleppmann-thesis} there is a choice function $c_2$ on $\cX_{\leq 2}$.  Let $c_1$ be the trivial choice function on $\cX_{1}$.

    Let $F = \FA{\bigcup \cX}$.  For each $X \in \cX$, define the \emph{counting homomorphism} $\#_X: F \to \bZ$ by 
    \[ \#_X(n_0x_0 + \cdots + n_kx_k) = \sum\limits_{x_i \in X} n_i. \]

    Let $G \leq F$ be the subgroup $G = \bigcap_{X \in \cX} \ker \#_X$.  By $\NSab$, $G$ admits a free basis $B$.

    Let $X \in \cX$.  If $X \in \cX_{\leq 2}$, let $c_3(X) = c_2(X)$.  Else, define $s_X: X \to X$ by $s_X(x) = c_2(X \setminus \{x\})$.  If $\ran s_X \neq X$, then we may set $c_3(X) = c_2(\ran s_X) \in X$.  
    
    Thus, we assume that $\ran s_X = X$.  Hence, using that $|X| = 3$, we know that $s_X$ gives a cyclic permutation of $X$.  Hence, $X = \{ x, s_X(x), s_X^2(x) \}$, for each $x \in X$.  For notational convenience, we fix some $x \in X$ and write $X = \{x_0 = x, x_1 = s_X(x), x_2 = s_X^2(x) \}$.  It will be clear in what follows that this choice of $x$ will not affect the definition of $c_3$.  We further assume any subscripts for $x$ or auxiliary variables are taken $\bmod\ 3$.

    Define $y_i = x_i - x_{i-1} \in G$.  Hence, we may write $y_i$ in terms of the basis $B$:
    \[ y_i = n_0^i b_0^i + \cdots + n_{k_i}^ib_{k_i}^i. \]
    (Here the superscripts are not powers, but an indication that the variables depend on $i$.)

    Notice that $y_0 + y_1 + y_2 = 0$.  Hence, for a fixed $y_i$, we can look at how much cancellation is caused by $y_{i+1}$ and how much is caused by $y_{i+2}$.  More precisely, write $y_i = -y_{i+1} - y_{i+2}$.  Then, writing $y_{i+1}$ and $y_{i+2}$ in terms of the basis $B$, we obtain a maximal $c$ such that $y_{i+1} = r_{i+1} + c$ and $y_{i+2} = r_{i+2} - c$.  (Here $c$ is the ``canceled part'' and $r$ is the ``remainder''.)  Thus, $y_{i} = -r_{i+1} - r_{i+2}$ is a reduced word in $B$.  Define $p_j(y_i) = -r_j$ for each $j \in \{ i+1, i+2 \}$.

    We note the following two key properties of $p_j(y_i)$ which allow us to define the representative function $f_X$ and its auxiliary function $g_X$.
    \begin{claim}
    Let $i \neq j$.  Then:
        \begin{itemize}
            \item $p_j(y_i) = -p_i(y_j)$
            \item $y_i = p_{i+1}(y_i) + p_{i+2}(y_i)$
        \end{itemize}
    \end{claim}

    We omit the proof of the claim, which is not difficult, and which will be handled in full generality in the next argument.

    \medskip

    Let $f_X(x_i) = p_{i+1}(y_i)$.  Then
    \begin{align*}
        f_X(x_i) - f_X(x_{i-1}) &= p_{i+1}(y_i) - p_{i}(y_{i-1})\\
        &= p_{i+1}(y_i) + p_{i-1}(y_i)\\
        &= y_i\\
        &= x_i - x_{i-1}
    \end{align*}

    Thus, the function $g_X: X \to F$ given by $g_X(x) = x - f_X(x)$ is constant.  Write $\alpha_X$ for the single element in the image of $g_X$.  Then 
    \[\#_X(\alpha_X) = \#_X(x - f_X(x)) = \#_X(x) - \#_X(f_X(x)) = 1.\]  
    Thus, when we express $\alpha_X \in F$ in terms of the basis $\bigcup \cX$, the coefficients of each $x \in X$ cannot be the same.  Hence, we may fix the least such coefficient $n$ and let 
    \[Y = \{x \in X \mid\ \text{the coefficient of $x$ in spelling of $\alpha_X$ is}\ n\},\]
    which is a proper subset of $X$.  Thus, we may set $c_3(X) = c_2(Y)$.
\end{proof}

%%%%%%%%%%
%%%%%%%%%%
\subsection{Abelian Nielsen--Schreier implies the Axiom of Choice for families of finite sets}
%%%%%%%%%%
%%%%%%%%%%

We now upgrade the argument of the previous section to show that the Abelian Nielsen--Schreier theorem implies the Axiom of Choice for families of nonempty finite sets.  The strategy is the same; the biggest difference is in the definition of $f_X$ and verifying that it has the necessary properties.  

\begin{theorem}
\label{NSab implies ACfin}
    Over $\ZF$, $\NSab$ implies $\ACfin$.
\end{theorem}

\begin{proof}
    Let $\cX$ be a set such that every element $X \in \cX$ is finite.  As above, we assume that $\cX$ is closed under nonempty subsets and then each element $X \in \cX$ is replaced by $X \times \{X\}$.  Again, we implicitly identify $(x, X)$ with $x \in X$.  Write $\cX_n$ for the set of $X \in \cX$ with $|X| = n$ and $\cX_{\leq n}$ for $\bigcup_{i \leq n} \cX_i$.   For each $n < \omega$, we will define by induction a choice function $c_n$ on $\cX_{\leq n}$.  

    As before, let $F = \FA{\bigcup \cX}$ and let $\#_X: F \to \bZ$ be the counting homomorphism.  Let $G = \bigcap_{X \in \cX} \ker \#_X$.  By $\NSab$, $G$ has a basis $B$.

    We now proceed to define $c_n$.  The base case $n = 1$ is trivial and $n = 2$ appears as \cite[Prop 6.5]{Kleppmann-thesis}.  We write $c_1 \subseteq c_2$ for the choice functions on $\cX_{\leq 1}$ and $\cX_{\leq 2}$ respectively.  
    
    Now suppose that $n > 2$ and that we have defined $c_{n-1}$.  Let $X \in \cX_{\leq n}$.  If $X \in \cX_{\leq n-1}$, we set $c_n(X) = c_{n-1}(X)$.  Thus, we assume $X \in \cX_n$.  As before, define $s_X: X \to X$ by $s_X(x) = c_{n-1}(X \setminus \{x\})$.  
    
    If $\ran s_X \neq X$, then let $c_n(X) = c_{n-1}(\ran s_X)$.  Thus, we may assume that $s_X$ is a permutation of $X$.  Further, if $s_X$ has more than one orbit, say $s_X = t_0 \sqcup \cdots \sqcup t_{k-1}$ is the decomposition of $s_X$ into its orbits.  Then $k < n$ and $|t_i| < n$ for each $i < k$. Hence, we may define by first choosing a representative of each orbit and then choosing from the set of such representatives:
    \[c_n(X) = c_{n-1}\left(\{c_{n-1}(\dom t_i) : i < k \} \right).\]
    
    Thus, we assume that $s_X$ is a cyclic permutation of $X$.  Fix some $x \in X$ and write $X = \{ x_0 = x, x_1 = s_X(x), \ldots, x_{n-1} = s_X^{n-1}(x) \}$.  (Our proof will not depend on the choice of $x$.)  Assume all subscripts for auxiliary variables are taken $\bmod\ n$.  

    Set $y_i = x_i - x_{i-1} \in G$.  We write $y_i$ in terms of the basis $B$:
    \[ y_i = n_0^i b_0^i + \cdots + n_{k_i}^ib_{k_i}^i. \]
    (Again, the superscripts here are not powers; they indicate a dependence on $i$.)  
    
    Again, since $\sum_{i < n} y_i = 0$, we may examine the part of $y_i$ that cancels with $y_j$ for $j \neq i$.  This is where the added complexity arises as compared to the $n = 3$ case.  Indeed, the definition given in \cref{NSab implies AC_3} is no longer well-defined -- it is possible that many sub-sums of the coefficients of a particular $b \in B$ all add to $0$ and hence terms in $y_j$ and $y_{j'}$ may both ``claim'' to cancel the same term in $y_i$, as in the following example. 
    
    \begin{example}
        For example, we may have, in terms of the basis $B = \{ a,b,c,d,e\}$
        \begin{align*}
            y_0 &= 3a - b - c - d + e\\
            y_1 &= - a + 3b - c - d - e\\
            y_2 &= - a - b + 3c - d + e\\
            y_3 &= - a - b - c + 3d - e
        \end{align*}
        Then we would expect 
        \[ p_1(y_0) = a - b + e\ \quad\ \text{and}\ \quad\ p_3(y_0) = a -d + e \]
        But then $p_1(y_0) + p_3(y_0) = 2a -b-d+ 2e$.  In particular, the $e$-component of $y_0$ has been double-counted!
    \end{example}

    \medskip

    To remedy this, for each distinct pair $i, j < n$, we define $p_j^f(y_i)$ and $p_j^r(y_i)$, which give different ways to interpret ``the $j$-part of $y_i$''.  Informally, $p^f_j(y_i)$ is the $j$-part of $y_i$, giving priority to cancellation by $y_k$ in the ``forward'' direction from $i$ in the ordering, while $p^r_j(y_i)$ is the $j$-part of $y_i$ giving priority to cancellation in the ``reverse'' direction from $i$ in the ordering.

    (In the example above, $p_1^f(y_0) = a -b + e$, while $p_1^r(y_0) = a - b$, since the $e$-term in $y_0$ has already been canceled by $y_3$.)

    To define $p_j(y_i)$, write each $y_i$ in terms of the basis $B$ as
    \[ (y_i)_B  = \sum_{b \in B} n_b(y_i) \cdot b \]
    where $n_b(y_i) = 0$ for all but finitely many $b$.    

   \begin{notation}
    Fix $b \in B$ and $0 \leq i,\ell < n$ with $\ell \neq 0$ and assume $n_b(y_i) \geq 0$.  The intuition for these functions is explained after the (long) definition.
        \begin{align*}
            s_{b,\ell}^f(y_i) &= \sum\limits_{0 \leq k \leq \ell} n_b(y_{i + k})\\
            t_{b,\ell}^f &=
                \min\{ s_{b,k}^f(y_i) \mid  0 \leq k \leq \ell\}\\
            p_{b,i + \ell}^f(y_i) &= \begin{cases}
                t_{b,\ell - 1}^f(y_i) - t_{b,\ell}^f(y_i)\ &\qquad \text{if}\ (\forall k \leq \ell)\, t_{b,k}^f(y_i) \geq 0\\
                t_{b,\ell-1}^f(y_i) &\qquad \text{if}\  t_{b,\ell}^f(y_i) < 0\ \text{and}\ (\forall k \leq \ell-1)\, t_{b,k}^f(y_i) \geq 0\\
                0 &\qquad\text{otherwise}
            \end{cases}
        \end{align*}
        If $n_b(y_i) < 0$, the minimum in the definition of $t_{b,\ell}^f$ becomes a maximum, and the case break in $p_{b,i+\ell}^f$ becomes a check of whether $t_{b,\ell}^f(y_i)$ is the first \emph{positive} value for $t_{b,*}^f(y_i)$.
        
        (When $y_i$ is clear from context, we may omit it from the notation.)

        The corresponding definitions for the reverse orderings are almost identical; we include them below.  Again, we assume that $n_b(y_i) \geq 0$; if $n_b(y_i) < 0$, the analogous changes are made to above.
           \begin{align*}
            s_{b,\ell}^r(y_i) &= \sum\limits_{0 \leq k \leq \ell } n_b(y_{i - k})\\
            t_{b,\ell}^r &= \min\{ s_{b,k}^r(y_i) \mid  0 \leq k \leq \ell\}\\
            p_{b,i-\ell}^r(y_i) &= \begin{cases}
                t_{b,\ell - 1}^r(y_i) - t_{b,\ell}^r(y_i)\ &\qquad \text{if}\ (\forall k \leq \ell)\, t_{b,k}^r \geq 0\\
                t_{b,\ell-1}^r(y_i) &\qquad \text{if}\  t_{b,\ell}^r(y_i) < 0\ \text{and}\ (\forall k \leq \ell-1)\, t_{b,k}^r(y_i) \geq 0\\
                0 &\qquad\text{otherwise}
            \end{cases}
        \end{align*}
        Finally, define 
        \begin{align*}
            p_j^f(y_i) &= \sum\limits_{b \in B} p_{b,j}^f(y_i) \cdot b\\
            p_j^r(y_i) &= \sum\limits_{b \in B} p_{b,j}^r(y_i) \cdot b\\
            p_j(y_i) &= p_j^f(y_i) + p_j^r(y_i)
        \end{align*}
    \end{notation}

    In words, $s_{b,\ell}^f$ is the partial sum of the coefficients of $b$ up to $i + \ell$; $t_{b,\ell}^f$ measures the ``threshold'' of the smallest partial sum we have seen thus far; $p^f_{b,i+\ell}$ keeps track of the coefficients which cause the threshold to decrease (respectively increase, when $n_b < 0$).  Since $s_{b,0}^f = n_b$, the intuition is that each time the partial sum reaches a new lower (respectively upper) threshold at stage $\ell$, we can assign responsibility to the coefficient of $b$ in $y_{i+\ell}$ for canceling with $n_b$.  This is true until the first time the threshold function is nonpositive (respectively nonnegative), at which point all of the original coefficient $n_b(y_i)$ has been canceled; thus, all remaining $p_{b,j}^f(y_i)$ are defined to be $0$.

    $p^f_j$ and $p^r_j$ are the elements of $G$ corresponding to these sequences of coefficients.

    \smallskip
    
    We claim that $p_j$ satisfies the analogous properties to those used in \cref{NSab implies AC_3}.

    \begin{claim}
    \label{clm:NSab implies ACfin:props of p}
        Let $i, j < n$ be distinct.  Then:
        \begin{sublemma}
            \item\label{it:props of p:sum} $y_i = \sum_{j \neq i} p^f_j(y_i) = \sum_{j \neq i} p^r_j(y_i)$
            \item\label{it:props of p:sum cor} $2y_i = \sum_{j \neq i} p_j(y_i)$.
            \item\label{it:props of p:swap indices} $p_j^f(y_i) = -p^r_i(y_j)$
            \item\label{it:props of p:swap indices cor} $p_j(y_i) = - p_i(y_j)$
        \end{sublemma}
    \end{claim}

    \begin{claimproof}
        Fix distinct $i, j < n$.
    
        Evidently \ref{it:props of p:sum cor} and \ref{it:props of p:swap indices cor} follow from \ref{it:props of p:sum} and \ref{it:props of p:swap indices} respectively.

        \ref{it:props of p:sum} follows from the observation that, for $\ell$ such that $t_k^f \geq 0$ for all $0 \leq k \leq \ell$, 
        \[ t_{b,\ell}^f + \sum\limits_{i < k \leq i + \ell} p_{b,k}^f = n_b. \]
        Since $s^f_{b,n-1} = \sum_{k < n} n_b(y_k) = 0$, there is a least $\ell$ such that $t^f_{b,\ell} \leq 0$.  
        It follows from the definition of  $p_{b,k}^f$ that
        \[ n_b = \sum\limits_{i < j \leq i + \ell} p_{b,j}^f = \sum\limits_{j \neq i} p_{b,j}^f\]
        since $p_{b,j}^f = 0$ for $i+\ell < j \leq i-1$.  
        Hence,
        \[ y_i = \sum\limits_{b \in B} p^f_j. \]

        \smallskip
        
        Towards \ref{it:props of p:swap indices}, we assume without loss of generality that $n_b(y_i) > 0$ and $n_b(y_j) < 0$; else $p_j^f(y_i) = 0 = -p^r_{i}(y_j)$.  Then, by definition, $t^f_{b,*}(y_i)$ and $t^r_{b,*}(y_j)$ are the least and greatest partial sums seen after $*$ steps, respectively.  
        We first show that, setting $\ell := j - i$, we have:
        \[ t^r_{b,\ell - 1}(y_j) + t^f_{b,\ell-1}(y_i) = s_{b,\ell}^f(y_i) = s^r_{b,\ell}(y_j) \tag{$\dagger$}\label{dagger}\]
        The second equality is tautological, and the first follows since $s_{b,\ell}^f(y_i) = s_{b,k}^f(y_i) + s_{b,\ell - k - 1}^r(y_j)$, so minimising the first summand maximises the second.

        Finally, we use \ref{dagger} to deduce \ref{it:props of p:swap indices}.  Indeed, rewriting the definition of $p^f_{b,j}(y_i)$ and $-p^r_{b,i}(y_j)$, we obtain (again, with $\ell = j - i$):
        \[ p^f_{b,j}(y_i) = 
        \begin{cases}
                t^f_{b,\ell-1} - s_{b,\ell}^f\ &\qquad \text{if}\ (\forall k \leq \ell)\, t_{b,k}^f \geq 0\ \text{and}\ 0 \leq s^f_{b,\ell} \leq t^f_{b,\ell}\\
                t_{b,\ell-1}^f &\qquad \text{if}\  s_{b,\ell}^f(y_i) < 0\ \text{and}\ (\forall k \leq \ell-1)\, t_{b,k}^f(y_i) \geq 0\\
                0 &\qquad\text{otherwise}
            \end{cases}
        \]
        and
        \[ -p^r_{b,i}(y_j) = 
        \begin{cases}
                 s_{b,\ell}^r - t^r_{b,\ell-1}\ &\qquad \text{if}\ (\forall k \leq \ell)\, t_{b,k}^r \leq 0\ \text{and}\ 0 \geq s^r_{b,\ell} \geq t^r_{b,\ell}\\
                -t_{b,\ell-1}^r &\qquad \text{if}\  s_{b,\ell}^r > 0\ \text{and}\ (\forall k \leq \ell-1)\, t_{b,k}^r \leq 0\\
                0 &\qquad\text{otherwise}
            \end{cases}
        \]
        Using that $s^f_{b,\ell}(y_i) = s^r_{b,\ell}(y_j)$ and \ref{dagger}, we obtain \ref{it:props of p:swap indices}.

        This completes the proof of the claim.
    \end{claimproof}

    The goal, as in the $n = 3$ case, is to define the representative function $f_X$ so that $f_X(x_i) - f_X(x_{i-1}) = y_i$.  (In fact, we will get $2y_i$ in this proof -- the factor of $2$ will not affect the argument.)  In the $n=3$ case, since $2+1 = 3$, our decomposition of $y_i$ into its ``parts'' involved two terms, and we could set up $f_X$ so that $f_X(x_i)$ and $-f_X(x_{i-1})$ each gave one of the terms.  

    For $n > 3$, we will define further auxiliary functions which handle the remainder of the parts of $y_i$, and the unwanted parts cancel.

    Define, for each distinct $i,j < n$:
    \[ q_j^f(y_i) = \sum\limits_{k = 0}^{j-1}p^f_{i + j - k}(y_{i - k})
    \]
    We similarly define $q_j^r(y_i) = \sum\limits_{k = 0}^{j-1}p^r_{i + j - k}(y_{i - k})$ and set $q_j(y_i) = q_j^f(y_i) + q_j^r(y_i)$.

    Then, for $*$ being $r$, $f$, or empty, we have
    \begin{align*}
        q_j^*(y_i) - q_{j}^*(y_{i-1}) &= \sum\limits_{k = 0}^{j-1}p^*_{i+j-k}(y_{i - k}) - \sum\limits_{k = 0}^{j-1} p^*_{i-1+j-k}(y_{i - k - 1})\\
        &= p^*_{i + j}(y_i) - p^*_{i}(y_{i-j})
    \end{align*}

    For $n$ odd, define the representative function 
    \[ f_X(x_i) = p_{i + 1}(y_i) + \sum\limits_{j = 2}^{\frac{n-1}{2}} q_{j}(y_i).
    \]

    For $n$ even, define the representative function
    \[ f_X(x_i) = p_{i + 1}(y_i) + q^f_{\frac n{2}}(y_i) + \sum\limits_{j=2}^{\frac{n-2}{2}} q_{j}(y_i)     
    \]

    We show that these have the desired property.

    \begin{claim}
    \label{clm:NSab-implies-ACfin:rep-function}
        $f_X(x_i) - f_X(x_{i-1}) = 2y_i$
    \end{claim}

    \begin{claimproof}
        First assume $n$ is odd.  Then
        \begin{align}
            f_X(x_i) - f_X(x_{i-1}) &= p_{i + 1}(y_i) + \sum\limits_{j = 2}^{\frac{n-1}{2}} q_j(y_i) - p_{i}(y_{i-1}) - \sum\limits_{j = 2}^{\frac{n-1}{2}} q_j(y_{i-1})\\
            &= p_{i + 1}(y_i) - p_{i}(y_{i-1}) + \sum\limits_{j = 2}^{\frac{n-1}{2}} q_j(y_i) - \sum\limits_{j = 2}^{\frac{n-1}{2}} q_j(y_{i-1})\\
            &= p_{i + 1}(y_i) + p_{i-1}(y_{i}) + \sum\limits_{j = 2}^{\frac{n-1}{2}} (q_j(y_i) - q_j(y_{i-1}))\\
            &= p_{i + 1}(y_i) + p_{i-1}(y_{i}) + \sum\limits_{j = 2}^{\frac{n-1}{2}} (p_{i+j}(y_i) + p_{i-j}(y_i))\\
            &= \sum_{j \neq i} p_{j}(y_i)\\
            &= 2y_i
        \end{align}

       Most lines follow from the definition and simple algebra.  Line (3) uses that $p_j(y_i) = -p_i(y_j)$ from \ref{it:props of p:swap indices cor} of \cref{clm:NSab implies ACfin:props of p}; line (4) uses the observation about a difference of $q_j$ functions above; line (6) is \ref{it:props of p:sum cor} of \cref{clm:NSab implies ACfin:props of p}.
        
        Now assume $n$ is even.  Then by the same reasoning, we obtain
        \begin{align*}
            f_X(x_i) - f_X(x_{i-1}) &= p_{i + 1}(y_i) + q^f_{\frac n{2}}(y_i) + \sum\limits_{j=2}^{\frac{n-2}{2}} q_j(y_i) - p_{i}(y_{i-1}) - q^f_{\frac n2}(y_{i-1}) - \sum\limits_{j=2}^{\frac{n-2}{2}} q_j(y_{i-1})\\
            &= p_{i + 1}(y_i) - p_{i}(y_{i-1}) + q^f_{\frac n2}(y_i) - q^f_{\frac n2}(y_{i-1}) + \sum\limits_{j=2}^{\frac{n-2}{2}} (q_j(y_{i}) -  q_j(y_{i-1}))\\
            &= p_{i+1}(y_i) + p_{i-1}(y_i) + p^f_{i + \frac n2}(y_i) + p^r_{i - \frac n2}(y_i) + \sum_{j=2}^{\frac{n-2}{2}} (p_{i+j}(y_i) + p_{i-j}(y_i))\\
            &= p_{i+1}(y_i) + p_{i-1}(y_i) + p_{i + \frac n2}(y_i) + \sum_{j=2}^{\frac{n-2}{2}} (p_{i+j}(y_i) + p_{i-j}(y_i))\\
            &= 2y_i
        \end{align*}
    \end{claimproof}

    Thus, we define $g_X(x_i) = 2x_i - f_X(x_i)$.  By \cref{clm:NSab-implies-ACfin:rep-function}, $g_X$ has constant value $\alpha_X$.  Hence
    \[\#_X(\alpha_X) = \#_X(2x - f_X(x)) = 2\#_X(x) - \#_X(f_X(x)) = 2.\] 

    Since $n > 2$, when we express $\alpha_X$ in terms of the basis $\bigcup \cX$, it must be the case that not all of the coefficients of elements of $X$ are equal.  Let $m \in \bZ$ be minimal such that $m$ is the coefficient of an element of $X$ in $\alpha_X$.  Then let $Y \subsetneq X$ be the set of $x \in X$ such that the coefficient of $x$ in $\alpha_X$ is $m$.  Define $c_{n}(X)  = c_{n-1}(Y)$. 
\end{proof}

%%%%%%%%%%
%%%%%%%%%%
\section{Independence from \texorpdfstring{$\DC_\kappa$}{DC_kappa}}\label{sec: independence from DCkappa}
%%%%%%%%%%
%%%%%%%%%%

We show that for every $\kappa$, the principle $\DC_\kappa$ does not imply $\NSab$ over $\ZF$. We use permutation models, also called Fraenkel--Mostowski (FM) models, which are models of $\ZFA$. Given $\kappa$, we define a permutation model $\fM_\kappa$ in which $\DC_\kappa$ holds. We adapt Kleppmann's argument to show that $\NSab$ fails in $\fM_\kappa$ \cite{Kleppmann-thesis}. We then use Pincus's transfer theorem to get a model of $\ZF$ in which $\DC_\kappa$ holds and $\NSab$ fails \cite{Pincus_AddingDC}. This is the first instance of an unbounded sequence of Choice principles that do not imply $\NSab$. As discussed in the introduction, it hints that $\NSab$ is equivalent to $\AC$. We refer the reader to \cite[Chapter 4]{Jech-1973} for background on permutation models and \cite[Part III(\S2)]{HowardRubin} for several examples.

\begin{definition}\label{def: FM model}
    Fix an ambient model $\fN$ of $\ZFA + \AC$ with universe $V$ and set of atoms $A$. Given a subgroup $G \leq \Sym(A)$, the action of $G$ on $A$ extends recursively to $V$.\smallskip
    
    For $x \in V$, define the \emph{stabilizer of $x$} as the subgroup
    \[ \Stab_G(x) = \{\pi\in G \mid \pi(x)=x\},\]
    and for $E\subseteq A$, define the \emph{pointwise stabilizer of $E$} as the subgroup
    \[ \Fix_G(E) = \{\pi\in G \mid \pi(a)=a \text{ for every } a\in E\}. \]
    We say that $E$ \emph{supports} $x \in V$ if $\Fix_G(E) \leq \Stab_G(x)$.\smallskip

    Let $\cF$ be a normal filter on the subgroups of $G$ containing the stabilizer of each atom. We say that $x\in V$ is \emph{$\cF$-symmetric} if $\Stab_G(x) \in \cF$, and \emph{hereditarily $\cF$-symmetric} if $x$ and every member of its transitive closure are $\cF$-symmetric.\smallskip
    
    The \emph{permutation model} or \emph{Fraenkel--Mostowski (FM)} model associated to $(A, G, \cF)$ is the model $\fM$ whose universe consists of the hereditarily $\cF$-symmetric elements of $V$.
\end{definition}

\begin{lemma}[folklore]\label{lem: folklore} Let $\kappa$ be an infinite cardinal in the ambient model. Suppose $\fM$ is a permutation model whose normal filter $\cF$ is closed under intersections of at most $\kappa$ many members. Then:
\begin{enumerate}
\item If $X \in \fM$ and $f:\lambda \to X$ is a function in the ambient model, for some ordinal $\lambda\leq \kappa$, then $f$ is in $\fM$.
\item $\fM$ satisfies $\DC_\kappa$. 
\item $\fM$ satisfies $\TC_\kappa$: for every set $Y$, either $Y$ injects into $\kappa$ or $\kappa$ injects into $Y$.
\end{enumerate}
\end{lemma}

\begin{proof} For (1), let $f: \lambda \to X$ be in the ambient model. Since $X$ is in $\fM$, $X$ is hereditarily $\cF$-symmetric. So, for each $\alpha \in \lambda$, $f(\alpha) \in X$ is hereditarily $\cF$-symmetric, hence in $\fM$. Thus, for each $\alpha\in \lambda$, $\Stab_G(f(\alpha)) \in \cF$. Since $\cF$ is closed under ${\leq\kappa}$-intersections,
\[ S = \bigcap_{\alpha \in \lambda} \Stab_G(f(\alpha)) \in \cF. \]
Every permutation in $S$ fixes each value of $f$. Since permutations of atoms fix all ordinals, every permutation in $S$ fixes the graph of $f$, so $f$ is $\cF$-symmetric. Since each pair $(\alpha,f(
\alpha))$ is in $\fM$, $f$ is hereditarily $\cF$-symmetric, hence $f$ is in $\fM$.

For (2), construct the sequence of length $\kappa$ in the ambient model, choosing each term to extend the sequence built so far. By (1), each initial segment and the resulting sequence are in $\fM$. (3) follows from (2), since $\DC_\kappa$ implies $\TC_\kappa$ \cite[Theorem 8.1(b)]{Jech-1973}.
\end{proof}

We now define the permutation model that we will use to show the desired independence result. Our model is motivated by Kleppmann's proof that the Boolean Prime Ideal theorem ($\BPIT$) does not imply $\NSab$ over $\ZF$. He showed that $\NSab$ fails in the Dawson--Howard model ($\cN_{29}$ in \cite{HowardRubin}) \cite[\S6.2]{Kleppmann-thesis}, which is known to satisfy $\BPIT$ \cite[Note~136]{HowardRubin}. To adapt his argument to $\DC_\kappa$, we allow supports of size at most $\kappa$ and take $\kappa^+$ many countably infinite disjoint blocks of atoms. The larger supports give $\DC_\kappa$ by Lemma~\ref{lem: folklore}, while the number of blocks ensures that every support of size at most $\kappa$ misses at least one block.

\begin{definition}\label{def: kappa block model} Fix an infinite cardinal $\kappa$ in the ambient model. Let $\fM_\kappa$ be the permutation model associated to $(A,G,\cF)$, defined as follows.
\begin{enumerate}
    \item $A=\bigcup_{i<\kappa^+} A_i$, where the $A_i$ are pairwise disjoint countably infinite sets of atoms.
    \item $G$ is the group of all permutations of $A$ that fix each $A_i$ setwise.
    \item $\cF$ is the filter generated by the pointwise stabilizers $\Fix_G(E)$ for $E\subseteq A$ of size at most $\kappa$.
\end{enumerate}
\end{definition}

\begin{theorem}\label{thm: DCkappa does not imply NSab} Fix an infinite cardinal $\kappa$. Over $\ZF$, $\DC_\kappa$ does not imply $\NSab$.
\end{theorem}

\begin{proof} We will first show that $\DC_\kappa$ does not imply $\NSab$ over $\ZFA$. In particular, we show that $\fM_\kappa$ satisfies $\DC_\kappa$ but not $\NSab$. In the ambient model, the union of at most $\kappa$ supports, each of size at most $\kappa$, has size at most $\kappa$, so $\cF$ is closed under intersections of at most $\kappa$ many elements. Thus, $\fM_\kappa$ satisfies $\DC_\kappa$ by Lemma~\ref{lem: folklore}.

To show that $\NSab$ fails in $\fM_\kappa$, we adapt Kleppmann's argument from \cite[\S6.2]{Kleppmann-thesis}. Let $F=\FA{A}$ be the free abelian group on $A$. For $\beta \in F$, let $C_A(\beta)$ denote the set of atoms occurring with nonzero coefficient in $\beta$. Each $C_A(\beta)$ is finite, since $\beta$ is a finite linear combination of atoms.

For each $i<\kappa^+$, let $\#_{A_i} : F \to \bZ$ be the counting homomorphism, as before (see Section~\ref{sec: NSab implies ACfin}). Define $K\leq F$ to be the subgroup
\[ K = \bigcap_{i<\kappa^+}\ker(\#_{A_i}). \]
That is, $K$ contains exactly those elements whose coefficients sum to zero on every $A_i$. Since every permutation in $G$ fixes each $A_i$ setwise, $K$ is in $\fM_\kappa$.

Suppose now that $K$ has a basis $B$ in $\fM_\kappa$. For $\beta\in K$, write
$\beta=\sum_{b\in B}n_b \cdot b$ and put
\[
    C_A^B(\beta)=\bigcup_{n_b\ne 0}C_A(b).
\]
Each $C_A^B(\beta)$ is finite, since only finitely many $n_b$ are nonzero.

Let $E$ be a support for $B$ of size at most $\kappa$. Enlarge $E$ to the union of all the $A_i$ it meets. Since each $A_i$ is countable, $E$ still has size at most $\kappa$.

Fix an $A_j$ disjoint from $E$. We claim that for distinct elements $x,y\in A_j$,
\[ C_A^B(x-y)\cap A_j=\{x,y\}. \]
Each of $x$ and $y$ occurs in at least one basis element used to express $x-y$. Every permutation of $A_j$ fixing $x$ and $y$, extended by the identity outside of $A_j$, fixes $B$ setwise and fixes $x-y$. By uniqueness of the basis expression, every such permutation therefore preserves $C_A^B(x-y)\cap A_j$. This finite set cannot contain any atom of $A_j\setminus\{x,y\}$. If there were such an atom, we could swap it with a fresh atom in $A_j$, leaving $x$ and $y$ fixed. This would move an atom out of $C_A^B(x-y)\cap A_j$, even though the permutation fixes this set setwise. So, $C_A^B(x-y)\cap A_j=\{x,y\}$, as desired.

Take distinct $a_1,a_2,a_3 \in A_j$. Some basis element $b$ in the expression of $a_1-a_3$ has a nonzero coefficient on $a_1$, so $a_1\in C_A(b)$. By the above claim, 
\[C_A(b)\cap A_j \subseteq C_A^B(a_1-a_3)\cap A_j =\{a_1,a_3\}.\] 
Since $\#_{A_j}(b) = 0$, the coefficient of $b$ on $a_3$ is also nonzero, so $a_3\in C_A(b)$.

Now, since $a_1 \in C_A(b)$, by the above claim, $b$ cannot occur in the expression of $a_2-a_3$. This means that $b$ occurs with a nonzero coefficient in the expression of
\[ a_1-a_2 = (a_1-a_3) - (a_2-a_3). \]
Since $a_3 \in C_A(b)$, $a_3 \in C_A^B(a_1-a_2)$, contradicting the above claim. Thus, $K$ does not have a basis in $\fM_\kappa$.

The argument in \cite[Example~2.16]{Kleppmann-thesis} also shows that $\neg\NSab$ is a boundable statement. Since $\fM_\kappa$ satisfies $\DC_\kappa$, Pincus's transfer theorem \cite{Pincus_AddingDC} gives a model of $\ZF+\DC_{\kappa}+\neg\NSab$, as desired.
\end{proof}

Since $\DC_\kappa$ implies the $\kappa$-trichotomy principle ($\TC_\kappa$) \cite[Theorem 8.1(b)]{Jech-1973}, we obtain:

\begin{cor} Fix an infinite cardinal $\kappa$. Over $\ZF$, $\TC_\kappa$ does not imply $\NSab$.
\end{cor}

It is worth noting that each of the principles $(\forall\kappa)\DC_\kappa$ and $(\forall\kappa)\TC_\kappa$ is equivalent to $\AC$ over $\ZF$ \cite[Theorem~8.1(c)]{Jech-1973}.

The argument in Theorem~\ref{thm: DCkappa does not imply NSab} can easily be modified to show that, for an infinite cardinal $\kappa$, the principle $\DC_\kappa$ does not imply $\NS$ over $\ZF$. However, since Niemiro's preprint presents a proof of the equivalence of $\NS$ and $\AC$ \cite{Niemiro-2026}, this modification would just say that $\DC_\kappa$ does not imply $\AC$ over $\ZF$, which is a well-known result \cite{Jech-1973}.

%%%%%%%%%%
%%%%%%%%%%
\section{Existence of transversals implies choice}\label{sec: existence of transversals}
%%%%%%%%%%
%%%%%%%%%%

In this last section, we note two equivalences of the Axiom of Choice which came up in our investigations, and of which we were unable to find an exact statement in the literature. In particular we show that the existence of transversals for cosets of normal subgroups of free groups, and for subgroups of free abelian groups respectively, each imply $\AC$.\footnote{For the converse direction, note that, under $\AC$, every family of cosets admits a choice function, whose range is a transversal.} The latter statement is a mild strengthening of Theorem 1 of \cite{Keremedis-1998}, in which he shows that the existence of transversals for quotients of arbitrary abelian groups is equivalent to $\AC$.  (This appears as Form 1 BX in \cite{HowardRubin}).  As noted in \cite{Keremedis-1998}, this equivalence also follows from the proof of (a) $\implies$ (d) in \cite[Theorem 2.1]{Blass-1979-inj-proj}.  Indeed, Blass' proof is already enough to deduce the second equivalence given here.

We expect that even the first equivalence is folklore, but we record it here as a reference for others.

\begin{proposition}
    The existence of transversals for cosets of normal subgroups of free groups is equivalent to $\AC$.
\end{proposition}

We provide two proofs; one which is more direct and set-theoretic, and another, purely algebraic argument, in which we show that the existence of transversals for cosets of normal subgroups of arbitrary groups follows from the existence of transversals for cosets of normal subgroups of free groups; hence, the latter principle implies $\AC$ by \cite{Keremedis-1998}.

\begin{proof}[First proof]
    Let $\cX$ be a set of nonempty pairwise disjoint sets and let $F = \F{\bigcup \cX}$.  For each $X \in \cX$, define the counting homomorphism $\#_X:F \to \bZ$ by 
    \[\#_X(x_0^{\varepsilon_0} \cdots x_{n-1}^{\varepsilon_{n-1}}) = \sum\limits_{x_i \in X} \varepsilon_i.\]
    We then define the subgroup $G \leq F$ by $G = \bigcap_{X \in \cX} \ker \#_X$.  Fix a transversal $T$ of the right cosets of $G$.  
    Let $x \in X \in \cX$.  Then $x \notin G$, so let $\hat x$ be the unique element of $T$ with $x \hat x^{-1} \in G$.  Since $x \notin G$, we have that $\hat x \neq 1$.  As a word in the original basis,
    \[ (\hat x)_{\bigcup\cX} = x_0^{\varepsilon_0} \cdots x_{n-1}^{\varepsilon_{n-1}}. \]
    Since $x \hat x^{-1} \in G$, we must have that $\sum_{x_i \in X} \varepsilon_i = 1$, so in particular, there is a letter $x_i$ in the word $\hat x$ with $x_i \in X$.

    Further, let $y \in X$.  Then there is $\hat y \in T$ with $y \hat y^{-1} \in G$.  Further, $y \hat x^{-1} \in G$, as well.  Thus, by the uniqueness condition for transversals, we must have that $\hat x = \hat y$.  Hence, we can choose an element of $X$ by taking the first representative of $X$ in $\hat x$.
\end{proof}

We now give the second, more algebraic proof.

\begin{proof}[Second proof] Alternatively, we can show that the existence of transversals for cosets of normal subgroups of free groups implies the general statement for arbitrary groups, hence, by \cite{Keremedis-1998}, $\AC$.

Let $G$ be a group and $H\leq G$ be a normal subgroup. Let $F=\F{G}$ be the free group on the underlying set of $G$ and $\pi:F\to G$ be the surjection $e_g\mapsto g$. Since $H$ is a normal subgroup of $G$, $\pi^{-1}(H)$ is a normal subgroup of $F$. By assumption, there is a transversal $T$ for $F/\pi^{-1}(H)$. We claim that $\pi(T)$ is a transversal for $G/H$.

Fix a coset $C=gH$ in $G/H$. Since $\pi(e_g)=g$, an element $w\in F$ satisfies $\pi(w)\in C$ exactly when $g^{-1}\pi(w)=\pi(e_g^{-1}w)\in H$. Thus, $\pi^{-1}(C)=e_g\pi^{-1}(H)$ is a single coset of $\pi^{-1}(H)$ in $F$. 

Since $T$ is a transversal, $T\cap\pi^{-1}(C)$ contains exactly one element $t$. Then, $\pi(t)\in \pi(T)\cap C$. Conversely, if $y\in \pi(T)\cap C$, then $y=\pi(s)$ for some $s\in T$. Since $\pi(s) \in C$, we have $s\in T\cap\pi^{-1}(C)$, so $s=t$ and $y=\pi(t)$. Hence, $\pi(T)\cap C$ contains the single element $\pi(t)$. Thus, $\pi(T)$ is a transversal for $G/H$, as desired.
\end{proof}

The second argument works for free abelian groups by simply starting with a free abelian group $G$ and taking $F=\FA{G}$. The first argument also works for free abelian groups right up until the last step -- when one picks the \emph{first} letter in the element $\hat x$ which is in the set $X$.  However, $\AC$ is equivalent over $\ZF$ to the Multiple Choice principle $\MC$ (whose definition can be found in \cref{def:abbr}).

\begin{proposition}
\label{transversals for cosets in free abelian groups implies AC}
    The existence of transversals for cosets of subgroups of free abelian groups is equivalent to $\AC$.
\end{proposition}

\begin{proof}
    Follow the first proof until the last sentence.  Instead of taking the first representative of $X$ in $\hat x$ (which is no longer defined, as we are now in an abelian group), let $X_0 \subseteq_{\mathrm{fin}} X$ be the set of all elements of $X$ that appear in $\hat x$.  This gives a multiple choice function on $\cX$.
\end{proof}

\bibliographystyle{alpha}
\bibliography{references}

\begin{thebibliography}{Kle15b}

\bibitem[Bla79]{Blass-1979-inj-proj}
Andreas Blass.
\newblock Injectivity, projectivity, and the axiom of choice.
\newblock {\em Transactions of the American Mathematical Society}, 255:31--59, 1979.

\bibitem[Bla83]{Blass-cohomology-1983}
Andreas Blass.
\newblock Cohomology {D}etects {F}ailures of the {A}xiom of {C}hoice.
\newblock {\em Transactions of the American Mathematical Society}, 279(1):257--269, 1983.

\bibitem[Bla84]{Blass1984}
Andreas Blass.
\newblock Existence of bases implies the axiom of choice.
\newblock In James~E. Baumgartner, Donald~A. Martin, and Saharon Shelah, editors, {\em Axiomatic Set Theory}, volume~31 of {\em Contemporary Mathematics}, pages 31--33. American Mathematical Society, 1984.

\bibitem[Ded77]{Dedekind-1877-finite-rank-free-ab}
Richard Dedekind.
\newblock Sur la th{\'e}orie des nombres entiers alg{\'e}briques.
\newblock {\em Bulletin des Sciences Math{\'e}matiques et Astronomiques (2e s{\'e}rie)}, 1(1):17--41, 1877.

\bibitem[ES52]{Eilenberg-Steenrod-1952}
Samuel Eilenberg and Norman Steenrod.
\newblock {\em Foundations of Algebraic Topology}, volume~15 of {\em Princeton Mathematical Series}.
\newblock Princeton University Press, 1952.

\bibitem[Guo26]{Guo-2026-vector-space}
Zihao Guo.
\newblock Bases over a fixed field and the axiom of choice, 2026.
\newblock Preprint: \url{https://arxiv.org/abs/2612.11596}.

\bibitem[How85]{Howard-FreeGps-1985}
Paul Howard.
\newblock {S}ubgroups of a {F}ree {G}roup and the {A}xiom of {C}hoice.
\newblock {\em Journal of Symbolic Logic}, 50(2):458--467, 1985.

\bibitem[How87]{Howard-LevelSets-1987}
Paul Howard.
\newblock The existence of level sets in a free group implies the {A}xiom of {C}hoice.
\newblock {\em Zeitschrift f\"ur mathematische {L}ogik und {G}rundlagen der {M}athematik}, 33(4):315--316, 1987.

\bibitem[HR98]{HowardRubin}
Paul Howard and Jean~E. Rubin.
\newblock {\em Consequences of the Axiom of Choice}, volume~59 of {\em Mathematical Surveys and Monographs}.
\newblock American Mathematical Society, 1998.

\bibitem[HT13]{Howard-Tachtsis-2013}
Paul Howard and Eleftherios Tachtsis.
\newblock On vector spaces over specific fields without choice.
\newblock {\em Mathematical Logic Quarterly}, 59(3):128--146, 2013.

\bibitem[Jec73]{Jech-1973}
Thomas~J. Jech.
\newblock {\em The {A}xiom of {C}hoice}, volume~75 of {\em Studies in Logic and the Foundations of Mathematics}.
\newblock North-Holland, 1973.

\bibitem[JS66a]{Jech-Sochor-1966-2}
Thomas~J. Jech and Anton{\'i}n Sochor.
\newblock {A}pplications of the {$\Theta$}-model.
\newblock {\em Bulletin de l'Acad\'emie Polonaise des Sciences, S\'erie des Sciences Math\'ematiques, Astronomiques et Physiques}, 14(7):351--355, 1966.

\bibitem[JS66b]{Jech-Sochor-1966-1}
Thomas~J. Jech and Anton{\'i}n Sochor.
\newblock {O}n {$\Theta$}-model of the {S}et {T}heory.
\newblock {\em Bulletin de l'Acad\'emie Polonaise des Sciences, S\'erie des Sciences Math\'ematiques, Astronomiques et Physiques}, 14(6):297--303, 1966.

\bibitem[Kar14]{Karagila-2012}
Asaf Karagila.
\newblock Embedding {O}rders into the {C}ardinals with $\mathsf{DC}_\kappa$.
\newblock {\em Fundamenta Mathematicae}, 226:143--156, 2014.

\bibitem[Ker98]{Keremedis-1998}
Kyriakos Keremedis.
\newblock Some equivalents of {AC} in algebra {II}.
\newblock {\em Algebra universalis}, 39:163--169, 1998.

\bibitem[Kle15a]{Kleppmann-thesis}
Philipp Kleppmann.
\newblock {\em {F}ree {G}roups and the {A}xiom of {C}hoice}.
\newblock PhD thesis, University of Cambridge, 2015.

\bibitem[Kle15b]{Kleppmann-NS-and-LOP}
Philipp Kleppmann.
\newblock {N}ielsen-{S}chreier and the {A}xiom of {C}hoice.
\newblock {\em Mathematical Logic Quarterly}, 61(6):458--465, 2015.

\bibitem[Kle15c]{Kleppmann-arxiv-2015}
Philipp Kleppmann.
\newblock {N}ielsen-{S}chreier implies the finite {A}xiom of {C}hoice, 2015.
\newblock Preprint: \url{https://arxiv.org/abs/1506.03435}.

\bibitem[L{\"a}u62]{Lauchli1962}
Hans L{\"a}uchli.
\newblock {A}uswahlaxiom in der {A}lgebra.
\newblock {\em Commentarii Mathematici Helvetici}, 37:1--18, 1962.

\bibitem[Lef42]{Lefschetz-1942}
Solomon Lefschetz.
\newblock {\em Algebraic Topology}, volume~27 of {\em American Mathematical Society Colloquium Publications}.
\newblock American Mathematical Society, 1942.

\bibitem[Lev30]{Levi-1930}
Friedrich Levi.
\newblock {\"U}ber die {U}ntergruppen freier {G}ruppen.
\newblock {\em Mathematische Zeitschrift}, 32:315--318, 1930.

\bibitem[Nie21]{Nielsen-1921}
Jakob Nielsen.
\newblock Om {R}egning med ikke-kommutative {F}aktorer og dens {A}nvendelse i {G}ruppeteorien.
\newblock {\em Matematisk Tidsskrift. B}, pages 77--94, 1921.

\bibitem[Nie26]{Niemiro-2026}
Matthew~A. Niemiro.
\newblock Nielsen--{S}chreier implies choice, 2026.
\newblock Preprint: \url{https://arxiv.org/abs/2612.02977}.

\bibitem[Pin77]{Pincus_AddingDC}
David Pincus.
\newblock Adding dependent choice.
\newblock {\em Annals of Mathematical Logic}, 11(1):105--145, 1977.

\bibitem[Sch27]{Schreier-1927}
Otto Schreier.
\newblock Die {U}ntergruppen der freien {G}ruppen.
\newblock {\em Abhandlungen aus dem Mathematischen Seminar der Universität Hamburg}, 5:161--183, 1927.

\bibitem[Tac18]{Tachtsis-NS-BPIT-2018}
Eleftherios Tachtsis.
\newblock A note on the deductive strength of the {N}ielsen-{S}chreier theorem.
\newblock {\em Mathematical Logic Quarterly}, 64(3):173--177, 2018.

\end{thebibliography}

\bigskip
\noindent\textsc{Dhruv Kulshreshtha}\\
Department of Mathematics, University of Wisconsin--Madison\\
\textit{Email:} \href{mailto:dkulshreshth@wisc.edu}{\texttt{dkulshreshth@wisc.edu}}

\medskip
\noindent\textsc{I.\ Scott}\\
Department of Mathematics, University of Wisconsin--Madison\\
\textit{Email:} \href{mailto:iscott6@wisc.edu}{\texttt{iscott6@wisc.edu}}

\end{document}